\documentclass[12pt,reqno]{amsart}

\usepackage[margin=2.5cm]{geometry}
\usepackage[english]{babel}
\usepackage[T1]{fontenc}
\usepackage{lmodern,mathtools,amssymb,amsthm,csquotes}
\usepackage[expansion=false]{microtype}
\usepackage[style=numeric,sortcites=true,giveninits=true,isbn=false]{biblatex}
\AtEveryBibitem{\clearfield{issn}\iffieldundef{doi}{}{\clearfield{url}}}
\usepackage[colorlinks=true,linkcolor=blue,citecolor=blue,urlcolor=blue]{hyperref}
\hypersetup{unicode=true,pdfauthor={Wilderich Tuschmann, Fernando Galaz-García, Lewis Tadman},pdftitle={Homotopy seven-spheres and diffeomorphism stability under a lower sectional curvature bound}}
\DeclareMathOperator{\diam}{diam}
\DeclareMathOperator{\Ric}{Ric}
\DeclareMathOperator{\Hess}{Hess}
\newtheorem{theorem}{Theorem}

\newtheorem{cor}[theorem]{Corollary}
\newtheorem{thm}{Theorem}[section]
\newtheorem{lemma}[thm]{Lemma}
\newtheorem{corollary}[thm]{Corollary}
\newtheorem{prop}[thm]{Proposition}
\theoremstyle{definition}
\newtheorem{remark}[thm]{Remark}
\numberwithin{equation}{section}

\newcommand{\R}{\mathbb R}
\newcommand{\HH}{\mathbb H}
\newcommand{\eps}{\varepsilon}
\newcommand{\rd}{g_{\mathrm{rd}}}
\DeclareMathOperator{\vol}{vol}
\newcommand{\id}{\mathrm{Id}}
\newcommand{\SO}{\mathrm{SO}}
\newcommand{\dgh}{d_{\mathrm{GH}}}
\newcommand{\xto}{\longrightarrow_{\mathrm{GH}}}
\newcommand{\diff}{\cong_{\mathrm{diff}}}

\allowdisplaybreaks[1]

\title[Homotopy seven-spheres and diffeomorphism stability]{Diffeomorphism stability under a lower sectional curvature bound}
\author[F. Galaz-García]{Fernando Galaz-García}
\address{Department of Mathematical Sciences, Durham University, Durham, United Kingdom}
\email{fernando.galaz-garcia@durham.ac.uk}
\author[Chao Qian]{Chao Qian}
\address{School of Mathematics and Statistics, Beijing Institute of Technology, Beijing 100081, P.R. China}
\email{6120150035@bit.edu.cn}
\author[L. Tadman]{Lewis Tadman}
\address{Department of Mathematical Sciences, Durham University, United Kingdom}
\email{lewis.tadman@durham.ac.uk}
\author[W. Tuschmann]{Wilderich Tuschmann}
\address{Institut für Algebra und Geometrie, Karlsruher Institut für Technologie (KIT), Karlsruhe, Germany}
\email{wilderich.tuschmann@kit.edu}
\date{\today}

\begin{document}

\begin{abstract}
We show that every smooth homotopy seven-sphere admits a sequence of metrics of sectional curvature greater than one converging in the Gromov--Hausdorff sense to a common Alexandrov space. The convergence is non-collapsed and the diameters tend to $\pi$. Our results imply that the Grove--Wilhelm Diffeomorphism Stability Question has a negative answer in every dimension $n\geq7$ and that the conclusion of the Grove--Shiohama Diameter Sphere Theorem cannot be strengthened to diffeomorphism, regardless of how close the diameter is to $\pi$. We also give a negative answer to Petrunin's question on the uniqueness of smoothings of Alexandrov spaces up to diffeomorphism.
\end{abstract}
\maketitle

\section{Introduction}\label{intro}

How much can we recover about a sequence of Riemannian manifolds from
its limit as a metric space? Under a lower bound on sectional curvature,
Perelman's stability theorem gives a topological answer. Let $(M_i,g_i)$
be a sequence of closed Riemannian $n$-manifolds with $\sec_{g_i}\geq\kappa$
for some fixed $\kappa\in\R$. Suppose that $(M_i,g_i)$ converges in the
Gromov--Hausdorff sense to a compact metric space $X$ of Hausdorff
dimension $n$. We call such a sequence non-collapsed. The limit is
an Alexandrov space of curvature at least $\kappa$,
and $M_i$ is homeomorphic to $X$ for all sufficiently large $i$
\cite[Introduction and Stability Theorem~1.1, p.~103]{Kap}.
In particular, $X$ is a topological manifold, although its distance
need not come from a smooth Riemannian metric (see
Proposition~\ref{prop:limit}).

Grove and Wilhelm asked whether the diffeomorphism type must also
stabilise \cite[Diffeomorphism Stability Question, p.~201]{GW}.
In their formulation $\kappa=-1$, which one can arrange by a common
rescaling. In the notation above, must there be an $N$ such that
$M_i$ and $M_j$ are diffeomorphic whenever $i,j\geq N$?
In dimension four, Pro and Wilhelm propose an affirmative answer
\cite[Theorem~B, p.~2]{PW4}. Diffeomorphism stability was already known to fail if the uniform lower
sectional curvature bound is replaced by a uniform contractibility
function \cite[Example~60, p.~19]{AlattarTadman2026}.

We give a negative answer to the original question of Grove and Wilhelm
in every dimension $n \geq 7$. In dimension seven we construct sequences of metrics of sectional curvature greater than one on all $15$ diffeomorphism types of homotopy
seven-spheres. The sequences have a common seven-dimensional limit
and their diameters tend to $\pi$ (Theorem~\ref{thm:A}).
Taking products with a fixed flat $(n-7)$-torus gives $15$ pairwise
non-diffeomorphic closed $n$-manifolds with non-negative sectional
curvature and a common $n$-dimensional limit $X$
(Corollary~\ref{cor:products}). Interleaving these sequences gives one
sequence converging to $X$ in which each of the $15$ diffeomorphism
types occurs infinitely often. All the manifolds are homeomorphic to $X$.

The diameters converge to
$\diam X$ and, by the volume convergence theorem of Burago, Gromov and
Perelman \cite[Theorem~10.8, p.~42]{BGP}, the volumes converge to
$\mathcal H^n(X)>0$. Fix $D>\diam X$ and $0<v<\mathcal H^n(X)$.
For every $\eps>0$ we can choose a representative of each type with
diameter at most $D$, volume at least $v$ and Gromov--Hausdorff distance
less than $\eps/2$ from $X$. Their pairwise Gromov--Hausdorff distances
are then less than $\eps$.

A two-sided sectional curvature bound gives a different conclusion.
For each $n$ and $C,D,v>0$ there is an $\eps=\eps(n,C,D,v)>0$ such
that any two closed Riemannian $n$-manifolds satisfying
\[
 |\sec|\leq C,\qquad \diam\leq D,\qquad \vol\geq v
\]
are diffeomorphic if their Gromov--Hausdorff distance is less than
$\eps$. On this class, the Lipschitz distance tends to zero uniformly
with the Gromov--Hausdorff distance
\cite[Definition~1.3, p.~3, and Theorem~3.9, p.~7]{Peters}.
Shikata's theorem then gives the diffeomorphism
\cite[Theorem~1, p.~79]{Shikata}. It follows that in any counterexample
to the Grove--Wilhelm question,
\[
 \limsup_{i\to\infty}\max\sec_{g_i}=+\infty.
\]
Otherwise volume convergence and the diameter bound would place the
sequence in one of the classes above. Since it is Cauchy in the
Gromov--Hausdorff distance, its diffeomorphism type would stabilise.
For the sequences in Theorem~\ref{thm:A} converging to a suspension,
the maximum sectional curvatures tend to infinity. 

More broadly, lower bounds on sectional curvature have traditionally
occupied a more fundamental position in global convergence theory than
upper bounds. Lower bounds are stable under Gromov--Hausdorff convergence
and lead naturally to the category of Alexandrov spaces, where comparison
geometry, compactness, and topological stability remain available even
when the limit is singular \cite[Introduction and Stability Theorem~1.1,
p.~103]{Kap}. Upper bounds, by contrast, have often appeared principally
as regularity assumptions rather than as essential sources of global
structure.

Diffeomorphism finiteness alone does not imply stability.
With $n$, $C$ and $D$ fixed, Petrunin and Tuschmann proved that
simply connected closed $n$-manifolds with $|\sec|\leq C$,
$\diam\leq D$ and finite $\pi_2$ fall into finitely many diffeomorphism
types \cite[Theorem~0.1, pp.~736--737]{PT}. After normalising
$|\sec|\leq1$, Fang and Rong obtained the same finiteness conclusion
for closed $n$-manifolds of diameter at most $D$ with torsion $\pi_2$
and finite fundamental group of uniformly bounded exponent \cite[Corollary~0.7, p.~65]{FR}.
Neither result requires a lower volume bound. In our examples, for each fixed $n$,
only $15$ diffeomorphism types occur in the interleaved sequence,
yet all $15$ occur arbitrarily close to the same $n$-dimensional limit.
Together, these results show that upper sectional-curvature bounds play
a substantially deeper role in differentiable classification than their
secondary status in much of lower-curvature convergence theory might
suggest.

The examples constructed below therefore identify a sharp boundary in
geometric convergence. A uniform lower sectional-curvature bound controls
the limiting metric geometry and, in the non-collapsed case, eventually
determines the topology. It does not determine the smooth structure.
Two-sided curvature control crosses that boundary and restores
differentiable stability.

The Grove--Wilhelm question arose in connection with the diameter
sphere theorem of Grove and Shiohama \cite[Main Theorem, p.~202]{GS}, 
which asserts that a closed Riemannian $n$-manifold with sectional curvature at least one
and diameter greater than $\pi/2$ is homeomorphic to $\mathbb{S}^n$. 
Grove and Wilhelm showed that an affirmative answer to their stability
question would imply that every such manifold is diffeomorphic to $\mathbb{S}^n$.
They also raised the possibility that exotic spheres carry such metrics
\cite[Theorem~A and the discussion following it, p.~202]{GW}.
Wilking showed that one such metric on a given manifold yields metrics
on it with $\sec\geq1$ and diameter arbitrarily close to $\pi$
\cite[Corollary~1.8, p.~30]{Wil}.

A negative answer to the stability question alone would leave the
smooth diameter question open. Our examples answer it directly.
By Theorem~\ref{thm:A}, every exotic seven-sphere admits metrics with
sectional curvature greater than one and diameter arbitrarily close
to $\pi$. In particular, even replacing $\pi/2$ by any fixed number
less than $\pi$ does not give a differentiable sphere theorem in
dimension seven. See \cite[Problem~11, p.~128]{Grove}.

For comparison, the classical sphere theorem of Berger and Klingenberg
asserts that a simply connected closed Riemannian $n$-manifold with
$1/4<\sec\leq1$ is homeomorphic to $\mathbb{S}^n$
\cite[Sphere Theorem, p.~201]{GS}. In dimensions $n\geq4$, Brendle and
Schoen proved the differentiable conclusion under the weaker, pointwise
pinching condition \cite[Theorem~1, p.~287]{BS}. At each point the
smallest sectional curvature must be positive and the largest must
be less than four times the smallest.

Gromoll and Meyer constructed a non-negatively curved metric on an
exotic seven-sphere \cite[pp.~401--402, Theorem~1]{GM}. Grove and
Ziller gave such metrics on all Milnor spheres
\cite[Theorem~A and the discussion following it, p.~331]{GZ}, and
Goette, Kerin and Shankar obtained them on every homotopy seven-sphere
\cite[Theorem~A, p.~830]{GKS}. Recent preprints of He, Liu and Yau
\cite[Theorem~1.1, p.~2]{HLY} and Liu, Liu and Yau
\cite[Corollary~1.1, p.~3]{LLY} give metrics of strictly positive
sectional curvature on all these spheres. Our construction prescribes
a common limit together with the asymptotic diameters and volumes.

For $0<c<1$ let $X_c$ be the metric completion of
\begin{equation}\label{eq:limit}
 \big((0,\pi)\times \mathbb{S}^6,\,du^2+c^2\sin^2u\,\rd\big).
\end{equation}

\begin{theorem}\label{thm:A}
There exists $c_7\in(0,1)$ such that for every $0<c<c_7$ and every
smooth homotopy seven-sphere $\Sigma$ there is a sequence of metrics
$g_i$ on $\Sigma$ with $\sec_{g_i}>1$ and
\begin{enumerate}
    \item[(1)] $(\Sigma,g_i)\xto X_c$,
    \item[(2)] $\diam(\Sigma,g_i)\longrightarrow\pi$,
    \item[(3)] $\vol(\Sigma,g_i)\longrightarrow c^6\vol(\mathbb{S}^7,\rd)$.
\end{enumerate}

In particular, all $28$ oriented smooth structures and all $15$
unoriented diffeomorphism types occur at the same limit.

Moreover, for every $\eta>0$ there is a seven-dimensional Alexandrov
space $Y$ of curvature at least one, homeomorphic to $\mathbb{S}^7$, with
exactly one singular point and
\[
 \pi-\eta<\diam Y<\pi,
\]
which is a common non-collapsed Gromov--Hausdorff limit of metrics
with $\sec>1$ on all these spheres.
\end{theorem}

Theorem~\ref{thm:A} further provides a negative answer to a question of Petrunin \cite[Section~7.3, p.~177]{Pet}, who asked whether smoothings of Alexandrov spaces are unique up to diffeomorphism.

Our construction extends to a more general class of homotopy
spheres, introduced by Galaz-García \cite[Section~2.1]{GG}
under the name of \emph{star homotopy spheres}, or simply
\emph{star spheres}. This class includes all homotopy
seven-spheres and exotic spheres in infinitely many dimensions
\cite[Theorem~A]{GG}. For $n\geq4$
write $X_c^n$ for the spherical suspension of $(\mathbb{S}^{n-1},c^2\rd)$,
so that $X_c^7=X_c$.

\begin{theorem}\label{thm:B}
Let $k\geq2$, $k\not\equiv63\pmod{64}$ and $n=4k+3$. There exist
an exotic sphere $\Sigma^n$ and $c_n\in(0,1)$ such that, for every
$0<c<c_n$ and each $M\in\{\mathbb{S}^n,\Sigma^n\}$, there is a sequence
of metrics $g_i$ on $M$ with $\sec_{g_i}>1$ and
\begin{enumerate}
    \item[(1)] $(M,g_i)\xto X_c^n$,
    \item[(2)] $\diam(M,g_i)\longrightarrow\pi$,
    \item[(3)] $\vol(M,g_i)\longrightarrow c^{n-1}\vol(\mathbb{S}^n,\rd)$.
\end{enumerate}
For every $\eta>0$ the two spheres also admit a common non-collapsed
limit under $\sec>1$ with exactly one singular point and diameter
in $(\pi-\eta,\pi)$.
\end{theorem}

Positive sectional curvature on these spheres follows from
\cite[Corollary~B]{GG}, using the compatible disks of Deng, Hu and
Zhang \cite[Proposition~5.1]{DHZ} and the gluing theorem of Reiser
and Wraith \cite[Theorem~A(i)]{RW}. In dimension eleven, the family
of Deng, Hu and Zhang already includes exotic spheres. Theorem~\ref{thm:B}
prescribes the limit and controls the diameter. In particular, both
diffeomorphism stability and the differentiable diameter sphere
theorem fail in each of these dimensions.

The $15$ types in Theorem~\ref{thm:A} remain distinct after taking products with a flat torus.

\begin{cor}\label{cor:products}
Let $n>7$ and let $T^{n-7}$ be a fixed flat torus. For every $0<c<c_7$
the space $X_c\times T^{n-7}$ is a common non-collapsed Gromov--Hausdorff
limit of $15$ pairwise non-diffeomorphic closed $n$-manifolds with
non-negative sectional curvature. One may take the products
$\Sigma\times T^{n-7}$ as $\Sigma$ ranges over the $15$
diffeomorphism types of homotopy seven-spheres.
\end{cor}

For $n>7$ the limit and the approximating manifolds in Corollary~\ref{cor:products} have fundamental group $\mathbb Z^{n-7}$, and we distinguish the $15$ products by passing to successive cyclic covers.

Can diffeomorphism stability also fail in every dimension $n>7$ if we further require the limit to be simply connected? Unlike for Corollary~\ref{cor:products}, note that each fixed $k\geq2$, the products $\Sigma\times \mathbb{S}^k$ are all diffeomorphic as $\Sigma$ ranges over the homotopy seven-spheres \cite[61--62]{DeSapio}. Thus, in dimensions eight, nine and eleven we use exotic spheres directly. For the remaining dimensions we use homotopy spheres of dimensions ten and thirteen whose stable normal invariants have order three, taking products with copies of $\mathbb{S}^2$ as needed. We answer this question affirmatively, even with the additional bound $\Ric\geq n-1$.

\begin{cor}\label{cor:sc}
For each $n>7$ there exist two homeomorphic, non-diffeomorphic,
simply connected closed $n$-manifolds $M$ and $N$, and sequences of
Riemannian metrics $g_i$ on $M$ and $h_i$ on $N$ satisfying
\[
 \sec_{g_i},\sec_{h_i}\geq0,\qquad \Ric_{g_i},\Ric_{h_i}\geq n-1,
\]
such that $(M,g_i)$ and $(N,h_i)$ converge in the Gromov--Hausdorff sense
to the same compact, simply connected $n$-dimensional Alexandrov space
with empty boundary and connected singular set.
\end{cor}

We now outline the proof of Theorem~\ref{thm:A}. The idea is to construct metrics on the homotopy seven-spheres which agree outside a disk of arbitrarily small diameter. Recall that every homotopy seven-sphere is obtained by gluing two disks along a power of a fixed diffeomorphism $\sigma$ of $\mathbb{S}^6$, see \eqref{eq:KM}. If we glue by $\sigma$ and one boundary carries the round metric $\rd$, the other must carry $\sigma^*\rd$. The main difficulty is to join these metrics through positively curved metrics, since $\sigma$ is not isotopic to the identity. To this end, we adapt the quotient construction of He, Liu and Yau \cite{HLY} and Liu, Liu and Yau \cite{LLY}. By varying the fibre radii and the connection, we obtain paths of positively curved metrics from $\rd$ to a metric $g_0$ and from $g_0$ to $\sigma^*g_0$. Pulling back the first path by $\sigma$ and reversing it gives a path from $\sigma^*g_0$ to $\sigma^*\rd$, see Proposition~\ref{prop:path}. Pullback and concatenation then give the paths for all $28$ oriented classes. For each path we construct a positively curved metric on an annulus such that, up to rescaling, the metrics induced on the concentric spheres follow the given path. We then fill the inner boundary with a round disk, see Proposition~\ref{disk}. The resulting disks have a common radial profile near the boundary. The key observation is that rescaling a disk changes its boundary radius but preserves the derivative of this profile at the boundary. Thus, for fixed $c>0$ sufficiently small, we can cap off a rescaled truncation of $X_c$ by arbitrarily small disks while preserving $\sec>1$, see Lemma~\ref{lem:attach}. Shrinking both disks and letting the scale factor tend to one gives the first assertion. Since only one disk and its smoothing depend on the attaching map, shrinking this disk alone gives a common limit with a single singular point.

In Sections~\ref{prelim}--\ref{discsec} we describe the attaching map, construct a path of positively curved metrics and fill the disks. We prove Theorem~\ref{thm:A} in Section~\ref{limits}. In Section~\ref{stability} we discuss the consequences of Theorem~\ref{thm:A} for diffeomorphism stability and the diameter sphere theorem. In Section~\ref{products} we prove Theorem~\ref{thm:B} and then Corollaries~\ref{cor:products} and~\ref{cor:sc}.

\subsection*{Acknowledgements and AI assistance}
Part of this work was done during the Dual Trimester Program \emph{Geometric Statistics: Theory, Application, and Computation} at the Hausdorff Research Institute for Mathematics, University of Bonn which FGG, LT and WT attended. All three thank the institute for its hospitality and support.

We used OpenAI Codex and Anthropic Claude to help develop and check arguments, locate references, revise the exposition and review drafts. The authors are responsible for the mathematical arguments, references and final text.

\section{The attaching map and the limit space}\label{prelim}

We fix the attaching maps for Theorem~\ref{thm:A} and the boundary
metrics they prescribe. After describing the common limit $X_c$,
we state the smoothing lemma used to construct the paths in
Section~\ref{path} and to preserve the radial coordinate in
Section~\ref{discsec}.

Identify $\mathbb{S}^3$ with the unit quaternions and write
\[
 \mathbb{S}^6
 =\{(p,w)\in\operatorname{Im}\HH\oplus\HH:|p|^2+|w|^2=1\}.
\]
Let $\mathbb{S}^3$ act on $\mathbb{S}^6$ by
$q\cdot(p,w)=(qpq^{-1},qwq^{-1})$. We use the smooth representative
of the Blakers--Massey map $\beta:\mathbb{S}^6\to\mathbb{S}^3$
given by Durán, Mendoza and Rigas \cite[Theorem~I, p.~5027]{DMR},
\begin{equation}\label{eq:beta}
 \beta(p,w)=
 \begin{cases}
  \dfrac{w}{|w|}\exp(\pi p)\dfrac{\bar w}{|w|},&w\neq0,\\[4pt]
  -1,&w=0.
 \end{cases}
\end{equation}
For $q\in\mathbb{S}^3$ and $x\in\mathbb{S}^6$ we have
\begin{equation}\label{eq:equivariance}
 \beta(q\cdot x)=q\beta(x)q^{-1}.
\end{equation}
Set $\sigma(x)=\beta(x)^{-1}\cdot x$. By \eqref{eq:equivariance},
$\beta(\beta(x)^{\pm1}\cdot x)=\beta(x)$. Thus $\sigma$ is a
diffeomorphism with inverse $x\mapsto\beta(x)\cdot x$, and
\[
 \sigma^j(x)=\beta(x)^{-j}\cdot x,\qquad j\in\mathbb Z.
\]

For the construction of the exotic diffeomorphism, see
Durán \cite[Theorem~II]{Dur}. We use the convention of Durán,
Püttmann and Rigas \cite[Section~4, p.~278]{DPR}. The inverse
$\sigma^{-1}$ is the reentrance of Durán and Rigas \cite{DR} and
is the attaching map used in \cite[Section~2]{ADPR}. See also
\cite[Section~7.1]{LLY}.

For $0\leq j\leq27$ put
\begin{equation}\label{eq:spheres}
 \Phi_j=\sigma^j,\qquad \Sigma_j=D^7\cup_{\Phi_j}(-D^7).
\end{equation}
We identify $x$ on the first boundary with $\Phi_j(x)$ on the
second, oppositely oriented boundary. To match the round metric
on the second boundary, the first must carry $\Phi_j^*\rd$.
We shall construct a metric on an annulus whose inner and outer
boundary metrics are positive multiples of $\rd$ and $\Phi_j^*\rd$,
respectively.

In the terminology of \cite[Section~2.1, (2.1)]{GG}, the
homotopy spheres $\Sigma_j$ in \eqref{eq:spheres} are star
spheres associated with the conjugation action of
$\mathbb{S}^3$ on $\operatorname{Im}\HH\oplus\HH$ and the
maps $x\mapsto\beta(x)^j$. We return to the general
construction in Section~\ref{products}.

In Section~\ref{limits} the two disks capping the truncated
suspension will shrink to the poles of $X_c$. We normalise
Hausdorff measure to agree with Riemannian volume and call a point
singular if its tangent cone is non-Euclidean. 

\begin{prop}\label{prop:limit} The proof follows from well-known results and we include it for the sake of completeness.
For $0<c<1$ the space $X_c$ is an Alexandrov space of curvature
at least one, homeomorphic to $\mathbb{S}^7$, with empty boundary.
Its only singular points are the two poles, each with space of
directions $(\mathbb{S}^6,c^2\rd)$. Moreover,
\[
 \diam X_c=\pi,\qquad \mathcal H^7(X_c)=c^6\vol(\mathbb{S}^7,\rd).
\]
\end{prop}

\begin{proof}
By \cite[Example~10.2.2 and Theorem~10.2.3(1)]{BBI}, the spherical
suspension of $(\mathbb{S}^6,c^2\rd)$ has curvature at least one
and diameter $\pi$. Its underlying space is the suspension of
$\mathbb{S}^6$, hence homeomorphic to $\mathbb{S}^7$. Rescaling
\eqref{eq:limit} at either pole gives the metric cone over
$(\mathbb{S}^6,c^2\rd)$, which is non-Euclidean since $c<1$.
The complement of the poles is smooth and all spaces of directions
have empty boundary. Integrating the volume form
$c^6\sin^6u\,du\,d\vol_{\rd}$ gives the asserted measure.
\end{proof}


We use the following version of the gluing theorem of
Reiser and Wraith \cite[Theorem~A(i) and Corollary~B]{RW},
for which Chen, Deng, Ni and Zhang
\cite[Lemma~9.1 and Appendix~A]{CDNZ} give a direct proof
by convolution in normal coordinates. We include the
uniformity statement for smooth families that we will need
below. Our convention for the second fundamental form is
$\mathrm{II}_\xi(X,Y)=g(\nabla_X\xi,Y)$. See also \cite[Theorem~3.2]{RW} for a family version under
the stronger assumption that the sum of the second
fundamental forms is positive definite.

\begin{lemma}\label{lem:smoothing}
Let two compact Riemannian manifolds with $\sec>\kappa$ have
isometric boundary components. Suppose that, under the identification,
the sum of their second fundamental forms with respect to the
outward normals is non-negative. The glued metric can be smoothed
in any prescribed collar while preserving $\sec>\kappa$. In common
normal coordinates $dt^2+h_t$ the smoothing changes only $h_t$.

For a smooth family over a compact interval, suppose that the
boundary inequality holds at every parameter, that
$\sec\geq\kappa+\nu$ for some $\nu>0$, and that the metrics have
uniform one-sided $C^3$ bounds in a common normal collar. Then one
can fix a collar and $\tau_0>0$ so that every smoothing width
$0<\tau<\tau_0$ gives a smooth family with $\sec>\kappa$.
Identical collar metrics give identical smoothings.
\end{lemma}

\begin{proof}
For a single metric the curvature assertion follows from
\cite[Theorem~A(i) and Corollary~B]{RW}, taking $k=1$.
For the additional assertions we use the explicit smoothing
construction of Chen, Deng, Ni and Zhang
\cite[Appendix~A]{CDNZ}, which replaces $h_t$ by
\[
 h_t+\chi(t)\big((\rho_\tau*h)_t-h_t\big),
\]
where $\chi$ is a fixed cutoff equal to one near the join and
$\rho_\tau$ is a mollifier of width $\tau$ in the normal variable
$t$. The formula preserves the normal coordinate and commutes
with differentiation in the family parameter.

On a common collar the slice metrics and their inverses are
uniformly bounded. The one-sided bounds control the errors in
\cite[(A.2)--(A.5)]{CDNZ}. The boundary inequality gives the
required sign in (A.10)--(A.12), hence a uniform error $C\tau$
on unit simple bivectors in (A.13). For sufficiently small $\tau$
the total error, including the change of metric, is less than
$\nu$. Where $\chi$ varies, convolution converges uniformly in
$C^2$, so the same choice of $\tau_0$ works throughout the family
after decreasing it if necessary.
\end{proof}

In particular, let $h$ be a fixed metric on the common boundary
and suppose that $h_t=F(t)^2h$, where the warping function $F$ is
positive, continuous and smooth up to $t=0$ from either side.
The sum of the outward second fundamental forms is
\[
 F(0)\big(F'(0^-)-F'(0^+)\big)h.
\]
Thus the boundary condition in Lemma~\ref{lem:smoothing} is
equivalent to $F'(0^-)\geq F'(0^+)$. The smoothing preserves the
warped product form, since it acts only on the scalar factor $F^2$.

\section{A path of positively curved metrics on the six-sphere}\label{path}

Our aim is to join $\rd$ to $\sigma^*\rd$ through metrics of
positive sectional curvature on $\mathbb{S}^6$, see Proposition~\ref{prop:path}. Since $\Phi_j=\sigma^j$, pullback and concatenation then give the $28$ paths needed in Section~\ref{discsec}, see Corollary~\ref{cor:paths}.

We adapt the quotient construction of He, Liu and Yau
\cite[Theorem~1.1]{HLY} and Liu, Liu and Yau \cite{LLY} to the
attaching sphere. We split $\mathbb{S}^6$ into two disks and
replace $\sigma$ by an isotopic diffeomorphism $\tau$ supported
in the interior of one disk. Gluing and smoothing two quotient
metrics gives a metric $g_0$ on $\mathbb{S}^6$.
The desired path has the form
\[
 \rd \longrightarrow g_0 \longrightarrow \tau^*g_0
     \longrightarrow \tau^*\rd \longrightarrow \sigma^*\rd.
\]
Varying a connection gives the path from $g_0$ to $\tau^*g_0$
(Lemma~\ref{lem:gauge}). Lemma~\ref{lem:capfamily} ensures positive
curvature along this path and as we vary the fibre radii to join
$g_0$ to a rotationally symmetric metric. The last two paths follow
by pullback and isotopy.

To construct $\tau$, recall that the action fixes $o=(0,1)$ and
$\beta(o)=1$. Write $x=\cos t\,o+\sin t\,\xi$ with
$\xi\in\mathbb{S}(o^\perp)$ and put
\[
 t_0=2\pi/3,\qquad B_N=\{t\leq t_0\},\qquad B_S=\{t\geq t_0\}.
\]
Choose a smooth $\psi:[0,\pi]\to[0,\pi]$ vanishing on a neighbourhood
of $[0,t_0]$ and equal to $t$ near $\pi$. Replacing $t$ by
$(1-v)t+v\psi(t)$, $0\leq v\leq1$, defines a smooth equivariant
homotopy $P_v$ of the identity. Near the poles these maps are
linear in normal coordinates. Each $\beta\circ P_v$ satisfies
\eqref{eq:equivariance}, so the same argument as for $\sigma$ shows
that
\[
 \tau_v(x)=\big(\beta(P_v(x))\big)^{-1}\cdot x
\]
is a diffeomorphism. Thus $\tau_v$ is an isotopy from $\sigma$ to
$\tau=\tau_1$. Set $a=\beta\circ P_1$. Then $a=1$ on a neighbourhood
of $B_N$ and $\tau(x)=a(x)^{-1}\cdot x$.

For $D=B_N$ or $B_S$ consider the free action
$q\cdot(x,u)=(q\cdot x,qu)$ on $D\times\mathbb{S}^3$. Every orbit
meets $D\times\{1\}$ once, so we identify the quotient with $D$ via
$\pi(x,u)=u^{-1}\cdot x$. Given a rotationally symmetric metric
$g_D$ and a smooth positive radial function $r$ on $D$, set
\begin{equation}\label{eq:connection}
 A_z=z\,a^{-1}da,\qquad G_z=g_D+r^2|du+A_zu|^2,\qquad 0\leq z\leq1.
\end{equation}
Here $A_z$ acts by left multiplication. By equivariance of $a$,
$du+A_zu$ transforms by left multiplication by $q$. Thus $G_z$
induces a quotient metric $\bar g_z^D$ on $D$.

\begin{lemma}\label{lem:gauge}
The metrics $\bar g_z^D$ are independent of $z$ near $\partial D$ and
satisfy $\bar g_1^D=(\tau|_D)^*\bar g_0^D$.
\end{lemma}

\begin{proof}
Near $\partial D$ we have $a=1$, so $A_z=0$. The equivariant map
$T(x,u)=(x,a(x)u)$ satisfies $T^*G_0=G_1$ since
$d(au)=a(du+A_1u)$. On the quotient it induces
$x\mapsto\pi(x,a(x))=\tau(x)$.
\end{proof}

To recover the base metric we keep $z=0$ and let the fibre
radius tend to infinity. We choose the two radii so that the
quotients remain positively curved and can be glued throughout
the deformation. We use the caps of
\cite[Theorem~A, Sections~2--5]{LLY} for the pair $(a,1)$.

On $B_S$ take $g_S=dt^2+\sin^2t\,\rd$, where $\rd$ denotes
the unit round metric on $\mathbb{S}(o^\perp)$. Put $F_0=\sin t_0$.
For $\gamma>0$ we define the northern metric $g_N$ and its
warping function $F$ by
\begin{equation}\label{eq:northbase}
 g_N=ds^2+F(s)^2\rd,\qquad
 F'(s)=\frac{\gamma}{\sqrt{\gamma^2+F(s)^2}},\quad F(0)=0.
\end{equation}
The northern disk has radius $\ell$, uniquely determined by
$F(\ell)=F_0$.
Choose a smooth increasing diffeomorphism
$s:[0,t_0]\to[0,\ell]$ linear near $0$ and equal to $\ell+t-t_0$
near $t_0$. Extend it by this last formula to $B_S$. Both base
metrics have positive curvature operator by
\cite[(3.5)--(3.7)]{LLY} and the roundness of $g_S$.

For $A,\eps>0$ and $0<\lambda\leq1$ set
\begin{equation}\label{eq:southradius}
 r_S^2=\frac{\eps}{\lambda}\exp(-\eps\lambda A\cos t),\qquad
 r_0=r_S(t_0),\qquad q_0=\frac{r_S'(t_0)}{r_0}
                       =\frac{\eps\lambda AF_0}{2}.
\end{equation}
With these boundary data take the northern radius of \cite[(3.9)]{LLY},
\begin{equation}\label{eq:northradius}
 r_N(s)=r_0\left(1-q_0\int_s^\ell\eta(v/\gamma)\,dv\right),
\end{equation}
where $\eta$ is smooth, nondecreasing, zero on $[0,1/4]$ and one
on $[1/2,\infty)$. Since $F'\leq1$, we have $\ell\geq F_0$.
Thus for $\gamma\leq F_0/2$ the radii agree to first order at the
common boundary. For fixed $A$ and $\gamma$ we take $\eps$ small
enough that $q_0\ell\leq1/2$ for all $0<\lambda\leq1$, so
$r_N\geq r_0/2$.

Write $\bar g_{z,\lambda}^D$ for the quotient metric in
\eqref{eq:connection} with $(g_D,r_D)=(g_N,r_N)$ on $B_N$
and $(g_D,r_D)=(g_S,r_S)$ on $B_S$. The factor $\lambda^{-1}$
in \eqref{eq:southradius} makes both radii tend to infinity as
$\lambda\downarrow0$.

\begin{lemma}\label{lem:capfamily}
There exist $A,\gamma,\eps>0$ such that on both disks the metrics
$\bar g_{0,\lambda}^D$ extend smoothly to $\lambda=0$ with
$\bar g_{0,0}^D=g_D$, and the quotient metrics have positive sectional
curvature along the two segments
\[
 (0,0)\longrightarrow(0,1)\longrightarrow(1,1)
 \quad\text{in the }(z,\lambda)\text{-plane}.
\]
\end{lemma}

\begin{proof}
For $z=0$ the differential of $\pi$ at $(x,1)$ sends $(v,w)$ to
$v-\mathcal D_xw$, where
$\mathcal D_x:\operatorname{Im}\HH\to T_xD$ is the infinitesimal
action. Since pullback by a Riemannian submersion preserves the norm
of covectors, for $\alpha\in T_x^*D$ we have
\begin{equation}\label{eq:cometric}
 |\alpha|^2_{(\bar g_{0,\lambda}^D)^{-1}}
 =|\alpha|^2_{g_D^{-1}}+r_D^{-2}|\alpha\circ\mathcal D_x|^2.
\end{equation}
By \eqref{eq:southradius} and \eqref{eq:northradius}, $r_D^{-2}$
extends smoothly to $\lambda=0$ with value zero. Inverting
\eqref{eq:cometric} gives the asserted extension.

We choose $A$ on $B_S$, then $\gamma$ on $B_N$, and finally take
$\eps$ sufficiently small for both disks. On $B_S$ we first consider
the segment $\lambda=1$. The connections $d+A_z$ form a smooth
family over $[0,1]$. The round base and unscaled round
fibre give $\kappa=\mu=1$ in \cite[Proposition~2.1]{LLY}. The curvature of
$d+A_z$, its covariant derivative and the fibre derivatives of its
vertical Killing fields are uniformly bounded by compactness.
For $\varphi=-A\cos t$ we have
\[
 -\Hess_{g_S}\varphi=-A\cos t\,g_S\geq (A/2)g_S.
\]
Choose $A$ so that $A/2$ exceeds the common threshold in
\cite[Proposition~2.1 and Corollary~2.3]{LLY}. With $A$ fixed,
$\|\varphi\|_{C^1}$ is bounded independently of $z$. Since
$r_S^2=\eps e^{\eps\varphi}$, the uniformity assertion at the end
of the proof of \cite[Proposition~2.1]{LLY} applies
(see also \cite[Corollary~5.2]{LLY}). For all sufficiently small
$\eps$, uniformly in $z$, the curvature operator of $G_z$ becomes
positive after addition of a four-form. A four-form vanishes on a
simple bivector paired with itself. Hence $G_z$ has positive
sectional curvature, as does its quotient by O'Neill's formula.

On $B_N$ the connection form $A_z$ vanishes for every $z$.
Let $L_0\geq1$ bound the operator norm of the infinitesimal action
on $\mathbb{S}(o^\perp)$ and set $C_\eta=\sup|\eta'|$. Choose
$\gamma>0$ so that
\[
 \gamma\leq F_0/2,\qquad 32L_0^2AF_0^3\gamma\leq1,\qquad
 32L_0^2AF_0(1+C_\eta)\gamma^3\leq1.
\]
These are the conditions in \cite[(3.5)]{LLY} with $A_0=A$ and
$F_a=F_0$ for the action on
$o^\perp=\operatorname{Im}\HH\oplus\operatorname{Im}\HH$.
This fixes $\ell$. By \eqref{eq:southradius}, uniformly for
$0<\lambda\leq1$,
\[
 0<\frac{q_0}{r_0^2}\leq\frac{\lambda^2AF_0}{2},\qquad
 q_0\ell=O(\eps),\qquad r_0q_0=O(\eps^{3/2}\sqrt\lambda).
\]
Thus $q_0\ell\leq1/2$ and $r_0q_0<1$ for small $\eps$.
The remaining hypotheses of
\cite[(3.8) and Proposition~3.2]{LLY} hold uniformly in $\lambda$,
so the northern quotients have positive sectional curvature.

It remains to treat $B_S$ along $z=0$ for $0<\lambda\leq1$.
Here $G_0$ is a warped product. Differentiating
\eqref{eq:southradius} and using $\cos t\leq-1/2$ gives
\[
 -\frac{\Hess_{g_S}r_S}{r_S}
 \geq\frac{\eps\lambda A}{4}(1-\eps\lambda A)g_S,\qquad
 |r_S'|=O(\eps^{3/2}\sqrt\lambda).
\]
The curvature operator of $G_0$ preserves the horizontal, mixed
and vertical summands. On these it is respectively the identity,
$(-\Hess_{g_S}r_S/r_S)\otimes\id$ and multiplication by
$(1-|\nabla r_S|^2)/r_S^2$. All three are positive for $\eps$
sufficiently small, independently of $\lambda$. O'Neill's formula
again gives positive sectional curvature on the quotient.
\end{proof}

We now glue these families to construct the path on $\mathbb{S}^6$.

\begin{prop}\label{prop:path}
There is a smooth path of metrics $h_s$, $0\leq s\leq1$, on $\mathbb{S}^6$,
constant near both endpoints, with
\[
 h_0=\rd,\qquad h_1=\sigma^*\rd,\qquad \sec_{h_s}>0.
\]
\end{prop}

\begin{proof}
We check the gluing condition at $t=t_0$ using the boundary
calculation of \cite[Proposition~5.1]{LLY}. On a common collar
$A_z=0$ and the action preserves $s$, so the quotient metrics
have the form $ds^2+H(s)$. Let $f(s)$ equal $F(s)$ on $B_N$ and
$\sin t$ on $B_S$, and write $\mathcal K_\xi$ for the infinitesimal
action on $\mathbb{S}(o^\perp)$. For each covector
$\alpha\in T_\xi^*\mathbb{S}(o^\perp)$, \eqref{eq:cometric} gives
\[
 H(s)^{-1}(\alpha,\alpha)
 = f(s)^{-2}|\alpha|^2_{\rd^{-1}}
   +r_D(s)^{-2}|\alpha\circ\mathcal K_\xi|^2.
\]
The second term agrees to first order across $s=\ell$, including
at $\lambda=0$, when it vanishes. Since $F(\ell)=\sin t_0$, the
induced metrics agree. Taking one-sided derivatives at $s=\ell$
gives
\[
 (H^{-1})'_- -(H^{-1})'_+
 =-2F_0^{-3}\big(F'(\ell)-\cos t_0\big)\rd^{-1}<0,
\]
where we used $F'(\ell)>0$ and $\cos t_0=-1/2$. Differentiating
the inverse shows that the sum of the second fundamental forms
with respect to the outward normals is
$\tfrac12(H'_- -H'_+)>0$. The inequality is uniform by
compactness of the boundary and the two parameter intervals.

Reparametrise both segments to be constant near their endpoints.
Lemma~\ref{lem:capfamily} and compactness give a common positive
lower curvature bound and uniform one-sided $C^3$ bounds on the
collar. Apply Lemma~\ref{lem:smoothing} with the same collar,
cutoff and smoothing width throughout. Denote the smoothed metrics
at $(0,0)$ and $(0,1)$ by $g_*$ and $g_0$, respectively. Along the
second segment the collars are independent of $z$ and $\tau$ is the
identity there. Thus smoothing preserves the pullback relation in
Lemma~\ref{lem:gauge}, giving the path
\[
 g_*\xrightarrow{\ \lambda\ } g_0\xrightarrow{\ z\ }\tau^*g_0.
\]

At $(0,0)$ smoothing preserves rotational symmetry. Write
\[
 g_*=ds^2+\widehat f(s)^2\rd,\qquad
 0\leq s\leq L_*,\qquad L_*=\ell+\pi-t_0.
\]
Interpolate $\widehat f$ linearly to $(L_*/\pi)\sin(\pi s/L_*)$.
Positive radial and tangential sectional curvature give
$\widehat f''<0$ and $|\widehat f'|<1$ in the interior, and both
inequalities persist under interpolation. In distance from
either pole the two profiles are odd with first derivative one and
negative third derivative. Thus smoothness and positive curvature
also persist at the poles. Finally interpolate $s(t)$ linearly to
$L_*t/\pi$ and rescale the resulting round metric to $\rd$.

Reversing this deformation and following the first segment gives
a path $P$ from $\rd$ to $g_0$. Follow $P$ by the second segment
from $g_0$ to $\tau^*g_0$, then by the reverse of $\tau^*P$.
The round metrics $\tau_v^*\rd$, with $v$ decreasing from $1$ to
$0$, join $\tau^*\rd$ to $\sigma^*\rd$. Reparametrising each path
to be constant near its endpoints completes the proof.
\end{proof}

\begin{corollary}\label{cor:paths}
For each $0\leq j\leq27$ there is a smooth path $h_{j,s}$,
$0\leq s\leq1$, of positively curved metrics on $\mathbb{S}^6$,
equal to $\rd$ near $s=0$ and to $\Phi_j^*\rd$ near $s=1$.
\end{corollary}

\begin{proof}
For $j=0$ take the constant path. For $j\geq1$ concatenate the
paths $(\sigma^i)^*h_s$ of Proposition~\ref{prop:path} for
$i=0,\ldots,j-1$. Each joins $(\sigma^i)^*\rd$ to
$(\sigma^{i+1})^*\rd$ and is constant near its endpoints.
\end{proof}

\section{Gluing the seven-disks}\label{discsec}

In Lemma~\ref{lem:attach} we construct metrics with $\sec>1$ on
the $\Sigma_j$ by capping off a common truncated suspension.
We first use the paths of Corollary~\ref{cor:paths} to prescribe
the metrics induced on the slices $\{t\}\times\mathbb{S}^6$ of
an annulus. Filling the inner boundary gives the disks of
Proposition~\ref{disk}, whose common boundary profile allows us
to shrink the two caps independently.

The logarithmic parametrisation below cancels the term in the
radial curvature that is linear in the velocity of the path.

\begin{lemma}\label{lem:annulus}
There exist $\eps\in(0,1)$ and $N>0$ such that, for every
$0\leq j\leq27$, the metric
\[
 g=dt^2+\eps^2t\,h_{j,\frac{\log t}{N}}
\]
has positive sectional curvature on $[1,e^N]\times\mathbb{S}^6$.
\end{lemma}

\begin{proof}
Put $s(t)=N^{-1}\log t$ and $f(t)=\eps\sqrt{t}$. The metric
induced by $g$ on the slice $\{t\}\times\mathbb{S}^6$ is
\[
 g_t=f(t)^2h_{j,s(t)}.
\]
In what follows we suppress $j$ and set $B_s=h_s^{-1}\partial_s h_s$.
The shape operator of the slices and the radial curvature
endomorphism are
\[
 S_t=\tfrac12g_t^{-1}\partial_tg_t
     =\frac{1}{2t}\left(\id+\frac{B_s}{N}\right),\qquad
 -\partial_tS_t-S_t^2
     =\frac{1}{4t^2}\left(\id-\frac{2\partial_sB_s+B_s^2}{N^2}\right).
\]

The $B_s$ term vanishes since its coefficient is
$-(f^2s')'/(2f^2)$ and $f^2s'=\eps^2/N$.

By compactness and finiteness of the family,
$\kappa_{\mathbb S}=\min_{j,s,\Pi}\sec_{h_{j,s}}(\Pi)>0$, and the tensors
$B_s$, $\partial_sB_s$ and $\nabla^{h_s}B_s$ are uniformly bounded.
For $g_t$-orthonormal vectors $X,Y$ tangent to a slice, the
curvature formulas \cite[(A.6)--(A.8)]{CDNZ} give, for all
sufficiently large $N$,
\[
 \sec_g(\partial_t,Y)\geq\frac{1}{8t^2},\qquad
 \sec_g(X,Y)\geq\frac{\kappa_{\mathbb S}}{f^2}-\frac{C}{t^2},\qquad
 |R_g(\partial_t,Y,Y,X)|\leq\frac{C}{Ntf}.
\]
In the last estimate only $B_s/N$ contributes to the covariant
derivative of $2tS_t$ along the slice. Differentiation in a
$g_t$-unit direction introduces a factor $f^{-1}$. Thus $C$ is
independent of $j,\eps,t$ and $N$.

Choose $\eps\in(0,1)$ so that $C\eps^2\leq\kappa_{\mathbb S}/2$. Since $t\geq1$,
the tangential sectional curvatures are at least $\kappa_{\mathbb S}/(2f^2)$.
Every two-plane admits an orthonormal basis of the form
$Y,u\partial_t+vX$, with $X,Y$ as above and $u^2+v^2=1$.
Its sectional curvature is bounded below by
\[
 \frac{u^2}{8t^2}+\frac{\kappa_{\mathbb S}v^2}{2f^2}-\frac{2C|uv|}{Ntf}.
\]
This quadratic form in $|u|/t$ and $|v|/f$ is positive definite
for $C^2/N^2<\kappa_{\mathbb S}/16$.
\end{proof}

By Corollary~\ref{cor:paths}, $h_{j,s(t)}$ equals $\rd$ near
$t=1$ and $\Phi_j^*\rd$ near $t=e^N$. We fill the inner end
with a round disk and normalise the outer boundary by rescaling.

\begin{prop}\label{disk}
There exist constants $L,b>0$ and positively curved metrics $\widehat g_j$
on $D^7$, $0\leq j\leq27$, each round near the centre and of the
form $dr^2+H_j(r)$ in polar coordinates about the centre.
The boundary lies at distance $L$ from the centre, and on a
collar of the boundary
\begin{equation}\label{eq:outer}
 \widehat g_j=dr^2+F(r)^2\Phi_j^*\rd,\qquad F(L)=1,\qquad F'(L)=b,
\end{equation}
where the smooth positive profile $F$ on the collar is independent
of $j$.
\end{prop}

\begin{proof}
The profile $f(t)=\eps\sqrt{t}$ in Lemma~\ref{lem:annulus}
satisfies $f(1)=\eps$ and $f'(1)=\eps/2$. Choose
$\sigma_0\in(\eps/2,1)$ and put $R=\eps/\sqrt{1-\sigma_0^2}$
and $w_0=R\arccos\sigma_0$. The round disk
\[
 dw^2+R^2\sin^2(w/R)\rd,\qquad 0\leq w\leq w_0,
\]
has boundary radius $\eps$ and outward profile derivative
$\sigma_0$. Thus the induced metrics agree, and the sum of the
outward second fundamental forms is
$\eps(\sigma_0-\eps/2)\rd>0$. By Lemma~\ref{lem:smoothing} we
obtain a smooth positively curved disk. The smoothing preserves
the radial coordinate, which equals $w_0+t-1$ on the annulus.
This coordinate gives distance from the centre, since it is
$1$-Lipschitz and increases at unit speed along radial segments.

Multiplying lengths by $\mu>0$ changes a radial profile $p$ to
\begin{equation}\label{eq:rescale}
 p_\mu(r)=\mu p(r/\mu),\qquad p_\mu'(r)=p'(r/\mu).
\end{equation}
Take $\mu=(\eps e^{N/2})^{-1}$ so that the outer boundary has
radius one. The radial length and the outer profile derivative
are then
\[
 L=\mu(w_0+e^N-1),\qquad b=f'(e^N)=\frac{\eps}{2}e^{-N/2}.
\]
In the rescaled distance coordinate $r$ we have
$t=e^N+(r-L)/\mu$ near the boundary. Hence the common profile
in \eqref{eq:outer} is
\[
 F(r)=\mu f\big(e^N+(r-L)/\mu\big)=\sqrt{1+2b(r-L)}.
 \qedhere
\]
\end{proof}

Write $D_j=(D^7,\widehat g_j)$ and $\mu D_j=(D^7,\mu^2\widehat g_j)$. By
\eqref{eq:rescale}, the boundary radius of $\mu D_j$ is $\mu$,
while the profile derivative remains $b$. Hence its boundary
has outward principal curvatures $b/\mu$. This allows us to fix
$c$ as the disks shrink.

Choose $c_7>0$ such that
\begin{equation}\label{eq:choose}
 c_7<\min\{1,b\},\qquad 2c_7L<1,
\end{equation}
and fix $0<c<c_7$. For $a>1$ consider the metric
\begin{equation}\label{eq:middle}
 g_a^{\mathrm{cyl}}=a^{-2}\big(du^2+c^2\sin^2u\,\rd\big),
 \qquad 0<u<\pi.
\end{equation}
In the arclength coordinate $u/a$ the profile $c\sin u/a$ has
derivative $c\cos u$. The radial and tangential sectional
curvatures are
\begin{equation}\label{eq:sect}
 K_{\mathrm{rad}}=a^2,\qquad
 K_{\mathrm{tan}}=a^2\left(1+\frac{1-c^2}{c^2\sin^2u}\right).
\end{equation}

\begin{lemma}\label{lem:attach}
For all sufficiently small $\delta_-,\delta_+>0$, every $a>1$
and every $0\leq j\leq27$, one can cap off the cylinder
$[\delta_-,\pi-\delta_+]\times\mathbb{S}^6$ with metric
$g_a^{\mathrm{cyl}}$ by scaled copies of $D_j$ and $D_0$ to obtain
a smooth metric with $\sec>1$ on $\Sigma_j$.
The metric agrees with $g_a^{\mathrm{cyl}}$ on
$[2\delta_-,\pi-2\delta_+]\times\mathbb{S}^6$. The upper cap and
its smoothing can be chosen independently of $j$ and $\delta_-$.
The two centres realise the diameter, which is
\begin{equation}\label{eq:L}
 D=\frac{\pi-\delta_- -\delta_++cL(\sin\delta_-+\sin\delta_+)}{a}.
\end{equation}
\end{lemma}

\begin{proof}
Set $\mu_\pm=c\sin\delta_\pm/a$. At $u=\delta_-$ attach
$\mu_-D_j$ by $y\mapsto(\delta_-,\Phi_j(y))$. The pullback of
the boundary metric of the cylinder is $\mu_-^2\Phi_j^*\rd$,
as required by \eqref{eq:outer}. At $u=\pi-\delta_+$ attach
$\mu_+D_0$ by the identity. Absorbing the cylinder into the
upper disk gives the gluing \eqref{eq:spheres}.

The cylinder has $\sec>1$ by \eqref{eq:sect}. The $28$ disks
have a common positive lower sectional curvature bound $\kappa_D$.
Since $\mu_\pm\leq c\delta_\pm$, their rescalings have sectional
curvature at least $\kappa_D/\mu_\pm^2>1$ for sufficiently small
$\delta_\pm$, uniformly in $a$ and $j$.

Let $h_\pm$ denote the induced metrics at the two joins.
The outward principal curvatures of the disks are $b/\mu_\pm$,
whereas those of the cylinder are $-c\cos\delta_\pm/\mu_\pm$.
Thus at either boundary the sum of the second fundamental forms
with respect to the outward normals is
\[
 \frac{b-c\cos\delta_\pm}{\mu_\pm}\,h_\pm
 \geq\frac{b-c}{\mu_\pm}\,h_\pm>0.
\]
Apply Lemma~\ref{lem:smoothing} on disjoint collars leaving
$[2\delta_-,\pi-2\delta_+]\times\mathbb{S}^6$ unchanged. For
fixed $a,c$ and $\delta_+$ the metrics on the upper collar are
independent of $j$ and $\delta_-$, so we use the same smoothing
there for all these choices.

The radial coordinate $t$ is unchanged by smoothing and has
total length $\mu_-L+(\pi-\delta_- -\delta_+)/a+\mu_+L=D$.
Away from the centres the metric has the form $dt^2+g_t$,
so $t$ and $D-t$ give the distances from the lower and upper
centres, respectively. The centres are distance $D$
apart, and for any two points $x,y$ we have
\[
 d(x,y)\leq\min\{t(x)+t(y),\,2D-t(x)-t(y)\}\leq D.\qedhere
\]
\end{proof}

\section{The homotopy seven-spheres and their common limits}\label{limits}

We now prove Theorem~\ref{thm:A}. After identifying the smooth
structures in \eqref{eq:spheres}, we show that shrinking both
disks in Lemma~\ref{lem:attach} gives the common limit $X_c$
(Proposition~\ref{prop:rates}). Since only the lower disk depends
on $j$, shrinking that disk alone gives a second common limit
with a single singular point.

Let $\Theta_7$ denote the group of oriented diffeomorphism classes
of homotopy seven-spheres under connected sum \cite{KM}. With the
orientation convention of \cite[(2.4)--(2.5)]{FLZ}, the description
of the attaching maps by Durán, Püttmann and Rigas
\cite[Theorem~1, p.~270, and Section~4, p.~278]{DPR} gives
\begin{equation}\label{eq:KM}
 [\Sigma_j]=j[\Sigma_1]\quad\text{in}\quad
 \Theta_7=\langle[\Sigma_1]\rangle\cong\mathbb Z/28\mathbb Z.
\end{equation}
Thus the gluings \eqref{eq:spheres} realise all $28$ oriented
classes. Reversing orientation sends $j$ to $-j$ modulo $28$.
Only $0$ and $14$ are fixed, leaving $15$ unoriented
diffeomorphism types.

\begin{remark}
For every diffeomorphism $f$ of $\mathbb{S}^6$, the metrics $\rd$
and $f^*\rd$ can be joined through positively curved metrics.
Postcomposition with a round reflection leaves $f^*\rd$ unchanged,
so we may assume that $f$ preserves orientation. By Cerf's
pseudo-isotopy theorem and the identification of twisted spheres
with homotopy spheres, the disk-gluing map induces an isomorphism
$\pi_0\operatorname{Diff}^+(\mathbb{S}^6)\cong\Theta_7$
\cite[Theorem~1 and Corollary~1, p.~156]{Poenaru}. Thus $f$ is isotopic to
some $\Phi_j$ by \eqref{eq:KM}. Append to the path of
Corollary~\ref{cor:paths} the pullbacks of $\rd$ along an isotopy
from $\Phi_j$ to $f$, chosen constant near its endpoints.
\end{remark}

Fix $0<c<c_7$. To shrink both disks, take
$\delta_-=\delta_+=\delta$ and $a=a_\delta=1+\delta^8$ in
Lemma~\ref{lem:attach}. Write $M_{j,\delta}=(\Sigma_j,g_{j,\delta})$
for the resulting manifolds. They have $\sec>1$ and agree on
the cylinder
\begin{equation}\label{eq:unchanged}
 U_\delta=[2\delta,\pi-2\delta]\times\mathbb{S}^6
 \quad\text{with metric }g_{a_\delta}^{\mathrm{cyl}}.
\end{equation}
We choose the exponent $8$ so that rescaling the cylinder changes
its volume by $o(\delta^7)$.

\begin{prop}\label{prop:rates}
Uniformly in $j$, as $\delta\downarrow0$ we have
\begin{align}
 \pi-\diam M_{j,\delta}&=2(1-cL)\delta+O(\delta^3),\label{eq:diamrate}\\
 \dgh(M_{j,\delta},X_c)&\leq C\delta,\label{eq:ghrate}\\
 \vol M_{j,\delta}&=c^6\vol(\mathbb{S}^7,\rd)+O(\delta^7).\label{eq:volrate}
\end{align}
\end{prop}

\begin{proof}
Expanding $\sin\delta$ in \eqref{eq:L} with $\delta_\pm=\delta$
and $a=1+\delta^8$ gives \eqref{eq:diamrate}.

For $Z=M_{j,\delta}$ or $X_c$, let $d_Z^U$ be the intrinsic
distance on the coordinate cylinder $U_\delta\subset Z$.
Each end has radial length $O(\delta)$, so $U_\delta$ is
$C\delta$-dense in $Z$. Moreover, for $x,y\in U_\delta$,
\[
 0\leq d_Z^U(x,y)-d_Z(x,y)\leq C\delta.
\]
Indeed, if a minimising geodesic enters an end, replace the
segment between its first and last intersections with the boundary
of that end by a boundary arc of length $O(\delta)$. This is
possible since each boundary sphere has radius $O(\delta)$.
One such replacement for each end suffices.

Pairing each point of $Z$ with a nearest point of $U_\delta$
therefore gives a correspondence of distortion $O(\delta)$
between $Z$ and $(U_\delta,d_Z^U)$. Under the coordinate
identification, $d_{M_{j,\delta}}^U=a_\delta^{-1}d_{X_c}^U$.
Since $d_{X_c}^U\leq\pi+C\delta$, the intrinsic distances differ
by $O(\delta^8)$. The triangle inequality for $\dgh$ now gives
\eqref{eq:ghrate}.

Each end of $M_{j,\delta}$ lies in a ball of radius $C\delta$
about its centre and hence has volume $O(\delta^7)$ by
Bishop--Gromov comparison. In $X_c$ the same estimate follows
by integrating $\sin^6u$ near the poles. On $U_\delta$ the volume
forms differ by the factor $a_\delta^{-7}=1+O(\delta^8)$.
Together with Proposition~\ref{prop:limit} this proves
\eqref{eq:volrate}.
\end{proof}

\begin{proof}[Proof of Theorem~\ref{thm:A}]
By \eqref{eq:KM}, every smooth homotopy seven-sphere is
diffeomorphic to some $\Sigma_j$. The first assertion follows
from Proposition~\ref{prop:rates} by taking $\delta_i\downarrow0$.

For the second assertion fix $\eta>0$. Choose $a>1$ close enough
to one and $\delta_+>0$ small enough that Lemma~\ref{lem:attach}
applies and $(\pi-2\delta_+)/a>\pi-\eta$. Attach the upper disk
and smooth the metric once, independently
of $j$ and $\delta_-$. The metric still agrees with
\eqref{eq:middle} on $(0,\pi-2\delta_+]\times\mathbb{S}^6$.
Let $Y$ be its metric completion at $u=0$.

For each $j$ and all large $i$, attach the lower disk at
$\delta_-=\delta_i$. The resulting manifold agrees with $Y$
from $u=2\delta_i$ to the upper centre. The remaining end in
each space has radial length and boundary diameter $O(\delta_i)$.
The distance comparison in Proposition~\ref{prop:rates} therefore
gives convergence to $Y$. A fixed open subcylinder gives a
uniform positive volume lower bound, so $Y$ is a seven-dimensional
Alexandrov space of curvature at least one.

By continuity of diameter under Gromov--Hausdorff convergence,
\eqref{eq:L} and $cL<1$ give
\[
 \pi-\eta<\frac{\pi-2\delta_+}{a}
 <\diam Y=\frac{\pi-\delta_++cL\sin\delta_+}{a}<\pi.
\]
As in Proposition~\ref{prop:limit}, the space of directions at
the added point is $(\mathbb{S}^6,c^2\rd)$. Since $c<1$ and the
rest of $Y$ is smooth, this is the unique singular point and
$Y$ has empty boundary. Topologically, $Y$ is a cone over
$\mathbb{S}^6$ capped by a disk, hence homeomorphic to $\mathbb{S}^7$.
\end{proof}

\begin{remark}
The metrics $g_{j,\delta}$ in Proposition~\ref{prop:rates} may be
chosen smoothly in $\delta$ for $0<\delta<\delta_0$. Take collars
of width $\theta\sin\delta/a_\delta$ with $\theta>0$ sufficiently
small that the disk collars lie in the region described by
\eqref{eq:outer}. Use a fixed cutoff in the normalised collar
coordinate.
By Lemma~\ref{lem:smoothing}, on each compact subinterval there
is a constant $\tau>0$ such that every convolution width in
$(0,\tau]$ is admissible. A smooth locally finite partition of
unity averages these local choices to a smooth positive width.
It is admissible since it never exceeds the largest contributing
width.

For fixed $j$ we identify the manifolds by the normalised radial
coordinate $t/\diam M_{j,\delta}$ and the $\mathbb{S}^6$-coordinate
on the cylinder. Since the attaching maps are independent of $\delta$,
these identifications are radial dilations in normal coordinates
at the two centres and hence extend smoothly across them.
\end{remark}

\section{Diffeomorphism stability and diameter pinching}\label{stability}

Theorem~\ref{thm:A} gives a negative answer to the diffeomorphism
stability question.

Let $M$ be a closed Riemannian $n$-manifold with $\sec\geq1$ and
$\diam M>\pi/2$. Grove and Wilhelm \cite[Section~1]{GW} constructed
a common $n$-dimensional Gromov--Hausdorff limit of metrics with
$\sec\geq1$ on $M$ and on $\mathbb{S}^n$
(see also \cite[Theorem~3.8, p.~130]{Grove}). Under the same
hypotheses, Wilking \cite[Corollary~1.8]{Wil} showed that $M$
admits metrics with $\sec\geq1$ and diameter arbitrarily close to
$\pi$. A single exotic sphere satisfying these hypotheses suffices
to disprove diffeomorphism stability \cite[Theorem~A]{GW}.

\begin{corollary}\label{cor:local}
Let $0<c<c_7$ and $0<v<c^6\vol(\mathbb{S}^7,\rd)$. Every
Gromov--Hausdorff neighbourhood of $X_c$ contains a metric on
each smooth homotopy seven-sphere satisfying
\[
 \sec>1,\qquad \diam>\pi/2,\qquad \vol>v.
\]
In particular, there is a non-collapsed sequence of closed
Riemannian seven-manifolds converging to $X_c$ and satisfying
these bounds in which each of the $15$ diffeomorphism types
occurs infinitely often.
\end{corollary}

\begin{proof}
For each $i\geq1$, Theorem~\ref{thm:A} gives a metric on each
type satisfying the three bounds and lying within $1/i$ of $X_c$.
Listing these finite families successively gives the sequence.
\end{proof}

\begin{remark}\label{rem:stability}
Recall, Perelman's stability theorem \cite[Theorem~1.1]{Kap} gives eventual
homeomorphism. Corollary~\ref{cor:local} answers the diffeomorphism
stability question of Grove and Wilhelm \cite{GW} negatively
(see also \cite[Question~1.9]{Wil} and
\cite[Definition~1.6, p.~247]{PSW}). Moreover, the space $Y$ in
Theorem~\ref{thm:A} has just one singular point and admits at least
$15$ smoothings up to diffeomorphism in the sense of
\cite[Section~7.3, p.~177]{Pet}. These smoothings can all be chosen
to agree on the upper cap. This gives a negative answer to
Petrunin's uniqueness question \cite[Section~9.1, p.~188]{Pet}.
\end{remark}

The diffeomorphism stability question admits an affirmative answer
if the limit has no $\delta$-singular points, for sufficiently small
$\delta=\delta(n)>0$ \cite[Proposition~6.1, p.~296]{KMS2001}. Each pole of $X_c$ is a compact singular stratum of codimension
seven, as is its product with a flat torus. These examples lie
outside the range of the stability theorem of Pro and Wilhelm
\cite[Theorem~C, pp.~11062--11063]{PW}, which requires compact
strata to have codimension at most three and non-compact strata
to have codimension at most two.

Theorem~\ref{thm:A} also shows that the conclusion of the diameter
sphere theorem of Grove and Shiohama \cite{GS} cannot be strengthened to diffeomorphism, even for diameters tending to $\pi$. This answers \cite[Problem~11, p.~128]{Grove} and, together with Corollary~\ref{cor:local}, \cite[Problem~2 and the diffeomorphism part of Problem~4]{AIM}.

\section{Higher-dimensional homotopy spheres and products}\label{products}

We first prove Theorem~\ref{thm:B} by isolating the role of the
fixed point in the construction of Section~\ref{path}. We then
prove Corollaries~\ref{cor:products} and~\ref{cor:sc}. In both
cases convergence passes to products. To distinguish their smooth
structures we use cyclic covers for the torus factors and stable
normal invariants for the two-sphere factors.

In the notation of the following
lemma, $\Sigma_{\rho,\beta}$ is the star sphere associated
with the orthogonal representation $\rho$ and the smooth
conjugation-equivariant map $\beta$. The additional assumption that $\rho$ has a nonzero fixed
vector allows us to localise the attaching map equivariantly,
as in Section~\ref{path}. In dimension seven, this role is
played by the fixed vector $o=(0,1)$.

\begin{lemma}\label{lem:fixed}
Let $V$ be an $m$-dimensional Euclidean space, $m\geq7$, and let
$\rho$ be an orthogonal representation of $\mathbb{S}^3$ on $V$
with a unit fixed vector $o$. Suppose that
$\beta:\mathbb{S}(V)\to\mathbb{S}^3$ is smooth and satisfies
$\beta(\rho(q)x)=q\beta(x)q^{-1}$. Set
\[
 \sigma_\beta(x)=\rho(\beta(x)^{-1})x,\qquad
 \Sigma_{\rho,\beta}=D(V)\cup_{\sigma_\beta}(-D(V)).
\]
Then $\mathbb{S}^m$ and $\Sigma_{\rho,\beta}$ admit both common
limits of Theorem~\ref{thm:B}, with $m$ in place of $n$ and a
constant $c_m>0$ depending on $\rho$ and $\beta$.
\end{lemma}

\begin{proof}
Equivariance gives $\beta(\sigma_\beta(x))=\beta(x)$, so
$\sigma_\beta$ is a diffeomorphism with inverse
$x\mapsto\rho(\beta(x))x$. Since $o$ is fixed, $\beta(o)$ is
central in $\mathbb{S}^3$, hence equal to $\pm1$. Replacing $\beta$
by $\beta(o)^{-1}\beta$ postcomposes $\sigma_\beta$ with the
orthogonal map $\rho(\beta(o))$, which extends over the second
disk. We may therefore assume $\beta(o)=1$.

Since $\rho$ fixes $o$, it preserves the radial coordinate about
$o$. Thus the localisation in Section~\ref{path} and the change
of connection in Lemma~\ref{lem:gauge} apply to $\rho$.
In Lemma~\ref{lem:capfamily}, choose $A$ for the compact family
of connections on the southern cap, using the potential
$-A\cos t$ in \cite[Corollary~2.3]{LLY}.
On the northern cap take $L_0\geq1$ bounding the infinitesimal
action on $\mathbb{S}(o^\perp)$ and apply
\cite[Proposition~3.2]{LLY}. The boundary calculation and the
interpolation of the radial profile in Proposition~\ref{prop:path}
now give a path from $\rd$ to $\sigma_\beta^*\rd$ through positively
curved metrics on $\mathbb{S}^{m-1}$.

Apply Lemma~\ref{lem:annulus} to this path and the constant path
at $\rd$. Its estimates use only the uniform curvature and tensor
bounds along the two paths. Proposition~\ref{disk} gives two
disks of common radial length $L$ and boundary slope $b>0$.
Choose $c_m<\min\{1,b,1/(2L)\}$ as in \eqref{eq:choose}. For
$0<c<c_m$ the sectional curvatures of the cylinder are still
given by \eqref{eq:sect}, and the boundary inequalities in
Lemma~\ref{lem:attach} give $\sec>1$ after smoothing.

Take $\delta_-=\delta_+=\delta$ and $a=1+\delta^8$. The distance
comparison in Proposition~\ref{prop:rates} gives convergence to
$X_c^m$, and \eqref{eq:L} gives convergence of the diameters to
$\pi$. Each end has volume $O(\delta^m)$ by Bishop--Gromov
comparison. Integrating the volume form
$a^{-m}c^{m-1}\sin^{m-1}u\,du\,d\vol_{\rd}$ on the common cylinder
gives the volume limit $c^{m-1}\vol(\mathbb{S}^m,\rd)$.
Fixing $a>1$ and the upper cap as in the proof of
Theorem~\ref{thm:A} and shrinking only the lower cap gives the
second limit, with a single singular point whose space of
directions is $(\mathbb{S}^{m-1},c^2\rd)$.
\end{proof}

\begin{proof}[Proof of Theorem~\ref{thm:B}]
Let $V=\R^3\oplus\HH^k$ and $\rho_k(q)(p,w)=(p,qw)$.
For the values of $k$ in the statement, Galaz-García
\cite[Theorem~A and (2.1)]{GG} gives a smooth
conjugation-equivariant map $\beta:\mathbb{S}(V)\to\mathbb{S}^3$
for which $\Sigma_{\rho_k,\beta}$ is exotic.
The map $\sigma_\beta$ is the inverse of the reentrance
$x\mapsto\rho_k(\beta(x))x$ of Durán and Rigas \cite{DR}.
It corresponds to the transition $\beta^{-1}$ in Sperança's
description \cite[Section~3.1, (3.1)--(3.6)]{Sp} and to the pair
$(\beta,1)$ in \cite[(1.1) and Theorem~A]{LLY}. Since $\dim V=4k+3$ and
$\rho_k$ fixes $\R^3$ pointwise, Lemma~\ref{lem:fixed} applies.
\end{proof}

Both product constructions use the following observation.
If $M_i\xto X$ without collapse and $P$ is a fixed closed
Riemannian manifold, then $M_i\times P\xto X\times P$ without
collapse. Matching equal $P$-coordinates preserves the distortion
bound since $s\mapsto\sqrt{s^2+t^2}$ is $1$-Lipschitz, and
$\dim(X\times P)=\dim X+\dim P$.

For our limits the tangent cone at $(x,p)$ is $T_xX\times T_pP$.
At a singular
pole of an $m$-dimensional limit the volume density is $c^{m-1}<1$.
Integration over Euclidean slices shows that taking the product
with $T_pP$ preserves this density. At every other point the
tangent cone is Euclidean. Hence
\[
 \operatorname{Sing}(X\times P)=\operatorname{Sing}(X)\times P.
\]
The spaces of directions are iterated spherical suspensions of
those of $X$, so $X\times P$ has empty boundary.

\begin{proof}[Proof of Corollary~\ref{cor:products}]
Take the products of the sequences in Theorem~\ref{thm:A} with
the fixed flat torus $T^{n-7}$. The sectional curvatures are
non-negative, and the common limit is $X_c\times T^{n-7}$.

To distinguish the products, suppose
$\Sigma\times T^k\diff\Sigma'\times T^k$ for homotopy
seven-spheres $\Sigma,\Sigma'$ and $k\geq1$.
Postcompose the diffeomorphism with a linear automorphism of the
torus factor so that it induces the identity on $\pi_1=\mathbb Z^k$.
It then lifts to the cyclic covers associated with the last circle
factor \cite[Proposition~3.3(c), p.~213]{HJ}, giving
\[
 (\Sigma\times T^{k-1})\times\R
 \diff(\Sigma'\times T^{k-1})\times\R.
\]
Since $\operatorname{Wh}(\mathbb Z^{k-1})=0$ and the closed
factors have dimension at least seven, Hausmann and Jahren
\cite[Theorem~4.1 and pp.~223--224]{HJ} give
$\Sigma\times T^{k-1}\diff\Sigma'\times T^{k-1}$.
Repeating the argument, with a new torus automorphism at each
step, gives $\Sigma\diff\Sigma'$.
\end{proof}

Replacing the torus by a sphere of dimension at least two
would identify all $15$ smooth structures. Indeed, every homotopy
seven-sphere bounds a parallelisable manifold \cite{KM}, so
De Sapio's result on products of spheres
\cite[pp.~61--62]{DeSapio} gives
\[
 \Sigma_j\times\mathbb{S}^k\diff
 \mathbb{S}^7\times\mathbb{S}^k\qquad(k\geq2).
\]
We use spheres of dimensions ten and thirteen for products with
two-spheres. In dimensions eight, nine and eleven we use the spheres
themselves.

\begin{prop}\label{prop:extension}
For each $m\in\{8,9,10,11,13\}$ there is an exotic sphere $\Sigma^m$
such that $\mathbb{S}^m$ and $\Sigma^m$ admit both a common
non-collapsed suspension limit and a common non-collapsed limit
with one singular point under $\sec>1$. For $m=10,13$ the chosen
sphere has stable normal invariant of order three.
\end{prop}

\begin{proof}
For $m=11$ apply Theorem~\ref{thm:B} with $k=2$.
For $m=8,9,10,13$ we use the attaching maps of Liu, Liu and Yau
\cite[Sections~7--8]{LLY} for the representation
\[
 V_{m-7}=\R^{m-7}\oplus\HH\oplus\operatorname{Im}\HH,\qquad
 \rho(q)(u,w,z)=(u,qw,qzq^{-1}).
\]
The first summand contains a unit fixed vector, so
Lemma~\ref{lem:fixed} applies in each case.

In dimension eight the reentrance of \cite[Section~7.1]{LLY}
represents the unique nonzero class of $\Theta_8$, which is
unchanged by inversion. In dimension nine take the class $\lambda$
of \cite[Section~7.2]{LLY}, using
$J_{\beta_\lambda}=\sigma_{\beta_\lambda^{-1}}$ in our convention.
In the notation of \cite[(7.5) and Theorem~8.2]{LLY}, take
$R_3[4b]$ in dimension ten and $R_6[c_{13}]$ in dimension thirteen.
The proof of \cite[Theorem~8.2]{LLY} identifies their stable
normal invariants as elements of order three in $\pi_m(G/O)$,
where $G$ is the stable monoid of homotopy equivalences of
spheres and $O$ is the stable orthogonal group.
\end{proof}

Positive sectional curvature on the exotic eight-sphere and the
order-three ten-spheres was obtained by Galaz-García
\cite[Theorems~A and~B]{GG8} using the models of Sperança
\cite{Sp}. For the nine-spheres see \cite{CDNZ,HLY9}.
In dimension eleven the even-subgroup construction is due to
Deng, Hu and Zhang \cite{DHZ}, and Galaz-García
\cite[Theorem~A, $b=2$]{GG} gives another example.
Chen, Deng and Ni \cite{CDN13} constructed positively curved
metrics on all homotopy thirteen-spheres.

We now use the order of the normal invariant to distinguish
the simply connected products.

\begin{lemma}\label{lem:s2}
Let $\Sigma^m$ be the sphere chosen in
Proposition~\ref{prop:extension} for $m=10$ or $13$. For every
$r\geq1$, the manifolds $\Sigma^m\times(\mathbb{S}^2)^r$ and
$\mathbb{S}^m\times(\mathbb{S}^2)^r$ are not diffeomorphic.
\end{lemma}

\begin{proof}
Let $G_3=\operatorname{Map}_1(\mathbb{S}^2,\mathbb{S}^2)$ denote
the space of degree-one maps. Suppose the products are diffeomorphic.
Since $m>2$, Proposition~2.3 of Schultz
\cite[pp.~144--145]{Sch} reduces the comparison up to almost
diffeomorphism to a comparison with a single sphere factor of
largest dimension, here $\mathbb{S}^2$. In this case the products
with that factor are diffeomorphic. In the proof, after arranging
that the comparison induces the identity on spherical homology,
Schultz compares the $\pi_m(G/O)$ components of the normal
invariants modulo the stabilised image associated with this factor.
The standard smoothing has zero normal invariant. Hence the
stable normal invariant of $\Sigma^m$ lies in
\begin{equation}\label{eq:schultz}
 \operatorname{im}\big(\pi_m(G_3)\longrightarrow\pi_m(G)
                    \longrightarrow\pi_m(G/O)\big).
\end{equation}

We show that this image is annihilated by two. Evaluation at a
point restricts on $\SO(3)$ to the circle bundle
$\SO(3)\to\mathbb{S}^2$, which induces a surjection on $\pi_m$
since $m>2$. Rotations map trivially to $\pi_m(G/O)$ because
their stabilisation factors through $O$. Subtracting a rotation
class, we may therefore represent any element of \eqref{eq:schultz}
by a class in the evaluation fibre. By adjunction and translation
between components of $\Omega^2\mathbb{S}^2$,
\[
 \pi_m\big(\operatorname{Map}_*^1(\mathbb{S}^2,\mathbb{S}^2)\big)
 \cong\pi_{m+2}(\mathbb{S}^2).
\]
Suspending based maps induces the usual stabilisation
$\Omega^2\mathbb{S}^2\to Q\mathbb{S}^0
=\operatorname*{colim}_k\Omega^k\mathbb{S}^k$.
Under the above identification the map to $\pi_m(G)=\pi_m^S$
is therefore stable suspension. The Hopf fibration
$\eta:\mathbb{S}^3\to\mathbb{S}^2$ induces a surjection on
$\pi_{m+2}$, so each class is of the form $\eta\circ\alpha$.
Its stabilisation is annihilated by two since the stable Hopf
element has order two. This contradicts the order-three assertion
of Proposition~\ref{prop:extension}.
\end{proof}

\begin{proof}[Proof of Corollary~\ref{cor:sc}]
For $n=8,9,11$ put $m=n$ and $r=0$. In the remaining dimensions
write $n=m+2r$ with $r\geq0$, taking $m=10$ for even $n\geq10$
and $m=13$ for odd $n\geq13$. Let $\Sigma^m$ be the sphere
chosen in Proposition~\ref{prop:extension} and set
\[
 M=\mathbb{S}^m\times(\mathbb{S}^2)^r,\qquad
 N=\Sigma^m\times(\mathbb{S}^2)^r,
\]
where $(\mathbb{S}^2)^0$ denotes a point. These manifolds are
simply connected and homeomorphic, since the attaching maps
extend topologically by coning. They are non-diffeomorphic by
the choice of $\Sigma^m$ when $r=0$ and by Lemma~\ref{lem:s2}
when $r>0$.

Use the sequences with common limit $Y$ having one singular
point $p$ in dimension $m$, and give each two-sphere its unit
round metric. The base metrics have $\sec>1$ and $\Ric>m-1$,
the two-spheres have $\Ric=1$, and mixed planes are flat.
Thus the products have $\sec\geq0$ and $\Ric\geq1$. They converge
without collapse to $Y\times(\mathbb{S}^2)^r$, which is simply
connected since $Y$ is homeomorphic to $\mathbb{S}^m$. This limit
has empty boundary and connected singular set
$\{p\}\times(\mathbb{S}^2)^r$ of codimension $m$.
\end{proof}

\renewcommand*{\bibfont}{\small}
\printbibliography

@article {ADPR,
       AUTHOR = {Abresch, Uwe and Dur{\'a}n, Carlos and P{\"u}ttmann, Thomas and
                 Rigas, A.},
        TITLE = {Wiedersehen metrics and exotic involutions of {E}uclidean
                 spheres},
      JOURNAL = {J. Reine Angew. Math.},
       VOLUME = {605},
        PAGES = {1--21},
         YEAR = {2007},
          DOI = {10.1515/CRELLE.2007.025},
       eprint = {math/0501091},
archivePrefix = {arXiv},
 primaryClass = {math.GT},
          URL = {https://doi.org/10.1515/CRELLE.2007.025},
}

@misc {CDNZ,
       AUTHOR = {Chen, Zhiqi and Deng, Shaoqiang and Ni, Junna and Zhang, Hui},
        TITLE = {Positive sectional curvature on homotopy nine-spheres},

         YEAR = {2026},
       eprint = {2610.03298v2},
archivePrefix = {arXiv},
 primaryClass = {math.DG},
          URL = {https://arxiv.org/abs/2610.03298v2},
}

@article {DPR,
       AUTHOR = {Dur{\'a}n, Carlos and P{\"u}ttmann, Thomas and Rigas, A.},
        TITLE = {An infinite family of {G}romoll--{M}eyer spheres},
      JOURNAL = {Arch. Math. (Basel)},
       VOLUME = {95},
       NUMBER = {3},
        PAGES = {269--282},
         YEAR = {2010},
          DOI = {10.1007/s00013-010-0161-x},
       eprint = {math/0610349},
archivePrefix = {arXiv},
 primaryClass = {math.DG},
          URL = {https://doi.org/10.1007/s00013-010-0161-x},
}

@misc {FLZ,
       AUTHOR = {Fang, Fuquan and Liu, Kefeng and Zhang, Liangdi},
        TITLE = {Infinitely many components of moduli spaces of positively curved
                 metrics on homotopy spheres},

         YEAR = {2026},
       eprint = {2612.12971v1},
archivePrefix = {arXiv},
 primaryClass = {math.GT},
          URL = {https://arxiv.org/abs/2612.12971v1},
}

@misc {GG,
       AUTHOR = {Galaz-García, Fernando},
        TITLE = {Positive sectional curvature on exotic spheres in infinitely many
                 dimensions},

         YEAR = {2026},
       eprint = {2610.31528v1},
archivePrefix = {arXiv},
 primaryClass = {math.DG},
          URL = {https://arxiv.org/abs/2610.31528v1},
}

@incollection {Grove,
       AUTHOR = {Grove, Karsten},
        TITLE = {Developments around positive sectional curvature},
    BOOKTITLE = {Surveys in differential geometry. {V}ol. {XIII}. {G}eometry,
                 analysis, and algebraic geometry: forty years of the {J}ournal of
                 {D}ifferential {G}eometry},
       SERIES = {Surv. Differ. Geom.},
       VOLUME = {13},
        PAGES = {117--133},
    PUBLISHER = {Int. Press},
      ADDRESS = {Somerville, MA},
     MRNUMBER = {2537084},
         YEAR = {2009},
          DOI = {10.4310/SDG.2008.v13.n1.a4},
       eprint = {0902.4419},
archivePrefix = {arXiv},
 primaryClass = {math.DG},
          URL = {https://doi.org/10.4310/SDG.2008.v13.n1.a4},
}

@article {GS,
       AUTHOR = {Grove, Karsten and Shiohama, Katsuhiro},
        TITLE = {A generalized sphere theorem},
      JOURNAL = {Ann. of Math. (2)},
       VOLUME = {106},
       NUMBER = {1},
        PAGES = {201--211},
     MRNUMBER = {500705},
         YEAR = {1977},
          DOI = {10.2307/1971164},
          URL = {https://doi.org/10.2307/1971164},
}

@article {GW,
       AUTHOR = {Grove, Karsten and Wilhelm, Frederick},
        TITLE = {Metric constraints on exotic spheres via {A}lexandrov geometry},
      JOURNAL = {J. Reine Angew. Math.},
       VOLUME = {487},
        PAGES = {201--217},
         YEAR = {1997},
          DOI = {10.1515/crll.1997.487.201},
          URL = {https://doi.org/10.1515/crll.1997.487.201},
}

@article {HJ,
       AUTHOR = {Hausmann, Jean-Claude and Jahren, Bj{\o}rn},
        TITLE = {A simplification problem in manifold theory},
      JOURNAL = {Enseign. Math.},
       VOLUME = {64},
       NUMBER = {1--2},
        PAGES = {207--248},
         YEAR = {2018},
          DOI = {10.4171/LEM/64-1/2-8},
       eprint = {1802.03186},
archivePrefix = {arXiv},
 primaryClass = {math.GT},
          URL = {https://doi.org/10.4171/LEM/64-1/2-8},
}

@misc {HLY,
       AUTHOR = {He, Yang-Hui and Liu, Ziran and Yau, Shing-Tung},
        TITLE = {Positive sectional curvature on all smooth 7-spheres},

         YEAR = {2026},
       eprint = {2609.29426v1},
archivePrefix = {arXiv},
 primaryClass = {math.DG},
          URL = {https://arxiv.org/abs/2609.29426v1},
}

@incollection {Kap,
    AUTHOR = {Kapovitch, Vitali},
     TITLE = {Perelman's stability theorem},
 BOOKTITLE = {Surveys in differential geometry. {V}ol. {XI}},
    SERIES = {Surv. Differ. Geom.},
    VOLUME = {11},
     PAGES = {103--136},
 PUBLISHER = {Int. Press, Somerville, MA},
      YEAR = {2007},
      ISBN = {978-1-57146-117-9},
   MRCLASS = {53C23 (53C20 53C21)},
  MRNUMBER = {2408265},
MRREVIEWER = {Yu\ Ding},
       DOI = {10.4310/SDG.2006.v11.n1.a5},
    eprint = {math/0703002},
    archivePrefix = {arXiv},
    primaryClass = {math.DG},
       URL = {https://doi.org/10.4310/SDG.2006.v11.n1.a5},
}

@misc {AIM,
       AUTHOR = {Kerin, Martin},
        TITLE = {Open problems in non-negative sectional curvature},
 HOWPUBLISHED = {Compiled for the Workshop on Manifolds with Non-negative Sectional
                 Curvature, American Institute of Mathematics, Palo Alto, CA},
         YEAR = {2007},
          URL = {https://aimath.org/WWN/nnsectcurvature/nnsectcurvature.pdf},
}

@article {KM,
       AUTHOR = {Kervaire, Michel A. and Milnor, John W.},
        TITLE = {Groups of homotopy spheres. {I}},
      JOURNAL = {Ann. of Math. (2)},
       VOLUME = {77},
       NUMBER = {3},
        PAGES = {504--537},
         YEAR = {1963},
          DOI = {10.2307/1970128},
          URL = {https://doi.org/10.2307/1970128},
}

@misc {LLY,
       AUTHOR = {Liu, Kefeng and Liu, Ziran and Yau, Shing-Tung},
        TITLE = {Strongly positively curved homotopy spheres from quaternionic
                 gluing},

         YEAR = {2026},
       eprint = {2612.01142v1},
archivePrefix = {arXiv},
 primaryClass = {math.DG},
          URL = {https://arxiv.org/abs/2612.01142v1},
}

@incollection {Pet,
       AUTHOR = {Petrunin, Anton},
        TITLE = {Semiconcave functions in {A}lexandrov's geometry},
    BOOKTITLE = {Surveys in differential geometry. {V}ol. {XI}},
       SERIES = {Surv. Differ. Geom.},
       VOLUME = {11},
        PAGES = {137--201},
    PUBLISHER = {Int. Press},
      ADDRESS = {Somerville, MA},
     MRNUMBER = {2408266},
         YEAR = {2007},
          DOI = {10.4310/SDG.2006.v11.n1.a6},
       eprint = {1304.0292},
archivePrefix = {arXiv},
 primaryClass = {math.DG},
          URL = {https://doi.org/10.4310/SDG.2006.v11.n1.a6},
}

@article {PSW,
       AUTHOR = {Pro, Curtis and Sill, Michael and Wilhelm, Frederick},
        TITLE = {The diffeomorphism type of manifolds with almost maximal volume},
      JOURNAL = {Comm. Anal. Geom.},
       VOLUME = {25},
       NUMBER = {1},
        PAGES = {243--267},
         YEAR = {2017},
          DOI = {10.4310/CAG.2017.v25.n1.a8},
          URL = {https://doi.org/10.4310/CAG.2017.v25.n1.a8},
}

@article {PW,
       AUTHOR = {Pro, Curtis and Wilhelm, Frederick},
        TITLE = {Diffeomorphism stability and codimension three},
      JOURNAL = {J. Geom. Anal.},
       VOLUME = {31},
       NUMBER = {11},
        PAGES = {11061--11113},
         YEAR = {2021},
          DOI = {10.1007/s12220-021-00673-6},
       eprint = {1606.01828},
archivePrefix = {arXiv},
 primaryClass = {math.DG},
          URL = {https://doi.org/10.1007/s12220-021-00673-6},
}

@article {Sch,
       AUTHOR = {Schultz, Reinhard},
        TITLE = {On the inertia group of a product of spheres},
      JOURNAL = {Trans. Amer. Math. Soc.},
       VOLUME = {156},
        PAGES = {137--153},
         YEAR = {1971},
          DOI = {10.1090/S0002-9947-1971-0275453-9},
          URL = {https://doi.org/10.1090/S0002-9947-1971-0275453-9},
}

@incollection {Wil,
       AUTHOR = {Wilking, Burkhard},
        TITLE = {Nonnegatively and positively curved manifolds},
    BOOKTITLE = {Surveys in differential geometry. {V}ol. {XI}},
       SERIES = {Surv. Differ. Geom.},
       VOLUME = {11},
        PAGES = {25--62},
    PUBLISHER = {Int. Press},
      ADDRESS = {Somerville, MA},
     MRNUMBER = {2408263},
         YEAR = {2007},
          DOI = {10.4310/SDG.2006.v11.n1.a3},
       eprint = {0707.3091},
archivePrefix = {arXiv},
 primaryClass = {math.DG},
          URL = {https://doi.org/10.4310/SDG.2006.v11.n1.a3},
}

@article{DR,
 author={Durán, Carlos E. and Rigas, A.},
 title={Equivariant homotopy and deformations of diffeomorphisms},
 journal={Differential Geom. Appl.}, volume={27}, year={2009}, pages={206--211}
}

@book{BBI, author={Burago, Dmitri and Burago, Yuri and Ivanov, Sergei}, title={A course in metric geometry}, series={Graduate Studies in Mathematics}, volume={33}, publisher={American Mathematical Society}, address={Providence, RI}, year={2001}, doi={10.1090/gsm/033}}

@article{DMR, author={Durán, Carlos E. and Mendoza, A. and Rigas, A.}, title={{Blakers--Massey} elements and exotic diffeomorphisms of {$S^6$} and {$S^{14}$} via geodesics}, journal={Trans. Amer. Math. Soc.}, volume={356}, year={2004}, pages={5025--5043}, doi={10.1090/S0002-9947-04-03469-5}}

@article{Dur, author={Durán, Carlos E.}, title={Pointed {Wiedersehen} metrics on exotic spheres and diffeomorphisms of {$S^6$}}, journal={Geom. Dedicata}, volume={88}, year={2001}, pages={199--210}, doi={10.1023/A:1013163427655}}

@article{GM, author={Gromoll, Detlef and Meyer, Wolfgang}, title={An exotic sphere with nonnegative sectional curvature}, journal={Ann. of Math. (2)}, volume={100}, year={1974}, pages={401--406}, doi={10.2307/1971078}}

@article{GZ, author={Grove, Karsten and Ziller, Wolfgang}, title={Curvature and symmetry of {Milnor} spheres}, journal={Ann. of Math. (2)}, volume={152}, year={2000}, pages={331--367}, doi={10.2307/2661385}}

@article{GKS, author={Goette, Sebastian and Kerin, Martin and Shankar, Krishnan}, title={Highly connected {$7$}-manifolds and non-negative sectional curvature}, journal={Ann. of Math. (2)}, volume={191}, year={2020}, pages={829--892}, doi={10.4007/annals.2020.191.3.3}}

@misc{PW4, author={Pro, Curtis and Wilhelm, Frederick}, title={Stability, finiteness and dimension four}, year={2020}, eprint={2006.02450}, eprinttype={arxiv}, eprintclass={math.DG}}

@misc{GG8, author={Galaz-García, Fernando}, title={Positive sectional curvature on the exotic {$8$}-sphere and order-three homotopy {$10$}-spheres}, eprint={2609.38126v2}, eprinttype={arxiv}, year={2026}}

@misc{HLY9, author={He, Yang-Hui and Liu, Ziran and Yau, Shing-Tung}, title={{Hitchin}'s {$\alpha$}-invariant and positive sectional curvature on homotopy {$9$}-spheres}, eprint={2610.33474v1}, eprinttype={arxiv}, year={2026}}

@misc{DHZ, author={Deng, Shaoqiang and Hu, Zhiguang and Zhang, Hui}, title={Positive sectional curvature and non-isometric circle actions on a family of eleven-spheres}, eprint={2609.32680v3}, eprinttype={arxiv}, year={2026}}

@misc{CDN13, author={Chen, Zhiqi and Deng, Shaoqiang and Ni, Junna}, title={Positive sectional curvature on all smooth {$13$}-spheres}, eprint={2611.10535v1}, eprinttype={arxiv}, year={2026}}

@article{Sp, author={Sperança, Llohann D.}, title={Pulling back the {Gromoll--Meyer} construction and models of exotic spheres}, journal={Proc. Amer. Math. Soc.}, volume={144}, year={2016}, pages={3181--3196}, doi={10.1090/proc/12945}}

@incollection{Poenaru, author={Poénaru, Valentin}, title={Travaux de {J. Cerf} (isotopie et pseudo-isotopie)}, booktitle={Séminaire Bourbaki 1969/70}, number={373}, pages={155--176}, year={1971}, url={https://www.numdam.org/item/SB_1969-1970__12__155_0/}}

@misc{RW,
 author={Reiser, Philipp and Wraith, David J.},
 title={A generalization of the {Perelman} gluing theorem and applications},
 year={2026},
 eprint={2308.06996v3},
 eprinttype={arxiv},
 eprintclass={math.DG}
}

@article{BGP,
  author = {Burago, Yu. D. and Gromov, M. L. and Perel'man, G. Ya.},
  title = {A. {D}. {Alexandrov} spaces with curvature bounded below},
  journal = {Russian Math. Surveys}, year = {1992}, volume = {47}, number = {2},
  pages = {1--58}, doi = {10.1070/RM1992v047n02ABEH000877}
}

@article{Peters,
  author = {Peters, Stefan}, title = {Convergence of {Riemannian} manifolds},
  journal = {Compositio Math.}, year = {1987}, volume = {62}, number = {1},
  pages = {3--16}, url = {https://www.numdam.org/item/CM_1987__62_1_3_0/}
}

@article{Shikata,
  author = {Shikata, Yoshihiro},
  title = {On a distance function on the set of differentiable structures},
  journal = {Osaka J. Math.}, year = {1966}, volume = {3}, number = {1},
  pages = {65--79}, doi = {10.18910/5262}
}

@article{PT,
  author = {Petrunin, Anton and Tuschmann, Wilderich},
  title = {Diffeomorphism finiteness, positive pinching, and second homotopy},
  journal = {Geom. Funct. Anal.}, year = {1999}, volume = {9}, number = {4},
  pages = {736--774}, doi = {10.1007/s000390050101}
}

@article{FR,
  author = {Fang, Fuquan and Rong, Xiaochun},
  title = {The second twisted {Betti} number and the convergence of collapsing {Riemannian} manifolds},
  journal = {Invent. Math.}, year = {2002}, volume = {150}, number = {1},
  pages = {61--109}, doi = {10.1007/s00222-002-0230-2}
}

@article{BS,
  author = {Brendle, Simon and Schoen, Richard},
  title = {Manifolds with {$1/4$}-pinched curvature are space forms},
  journal = {J. Amer. Math. Soc.}, year = {2009}, volume = {22}, number = {1},
  pages = {287--307}, doi = {10.1090/S0894-0347-08-00613-9}
}

@article{DeSapio,
  author  = {De Sapio, Rodolfo},
  title   = {Differential structures on a product of spheres},
  journal = {Comment. Math. Helv.},
  volume  = {44},
  year    = {1969},
  pages   = {61--69},
  doi     = {10.1007/BF02564512}
}

@article{KMS2001,
  author  = {Kuwae, Kazuhiro and Machigashira, Yoshiroh
             and Shioya, Takashi},
  title   = {Sobolev spaces, {L}aplacian, and heat kernel
             on {A}lexandrov spaces},
  journal = {Math. Z.},
  volume  = {238},
  number  = {2},
  year    = {2001},
  pages   = {269--316},
  doi     = {10.1007/s002090100252}
}

@article{AlattarTadman2026,
  author  = {Alattar, Mohammad and Tadman, Lewis},
  title   = {Regularity of Resolutions and Limits of Manifolds
             with a Uniform Contractibility Function},
  journal = {J. Geom. Anal.},
  volume  = {36},
  number  = {9},
  year    = {2026},
  eid     = {287},
  doi     = {10.1007/s12220-026-02539-1}
}

\end{document}